\documentclass[11pt]{amsart}

\usepackage[a4paper,margin=1.05in]{geometry}
\usepackage[T1]{fontenc}
\usepackage[utf8]{inputenc}
\usepackage{lmodern}
\usepackage{microtype}
\usepackage{amsmath,amssymb,amsthm}
\usepackage{enumitem}
\usepackage[pdfusetitle,hidelinks]{hyperref}
\usepackage[nameinlink,capitalize]{cleveref}

\newtheorem{theorem}{Theorem}[section]
\newtheorem{proposition}[theorem]{Proposition}
\newtheorem{corollary}[theorem]{Corollary}
\newtheorem{lemma}[theorem]{Lemma}
\theoremstyle{remark}
\newtheorem{remark}[theorem]{Remark}
\newtheorem{example}[theorem]{Example}

\crefname{theorem}{theorem}{theorems}
\crefname{proposition}{proposition}{propositions}
\crefname{corollary}{corollary}{corollaries}
\crefname{lemma}{lemma}{lemmas}
\crefname{remark}{remark}{remarks}
\crefname{example}{example}{examples}

\DeclareMathOperator{\Ext}{Ext}
\DeclareMathOperator{\Hom}{Hom}
\DeclareMathOperator{\Supp}{Supp}
\DeclareMathOperator{\grade}{grade}
\DeclareMathOperator{\depth}{depth}
\DeclareMathOperator{\pd}{pd}
\DeclareMathOperator{\cd}{cd}
\newcommand{\Mod}{\mathsf{Mod}}
\newcommand{\Cof}{\mathsf{Cof}}
\newcommand{\D}{\mathrm D}
\newcommand{\RHom}{\mathbf R\!\operatorname{Hom}}
\newcommand{\RGamma}{\mathbf R\Gamma}
\newcommand{\LComp}{\mathbf L\Lambda}

\title[Support-free Ext-finiteness]
{Grade and Postnikov obstructions to cofiniteness in local cohomology}

\author{David Kumallagov}
\date{}

\hypersetup{
  pdftitle={Support-free Ext-finiteness and Postnikov obstructions
  for cofinite local cohomology},
  pdfauthor={David Kumallagov},
  pdfsubject={Commutative algebra and local cohomology},
  pdfkeywords={local cohomology, cofinite modules, Ext-finiteness,
  Serre subcategories, Postnikov towers, derived completion}
}

\begin{document}

\begin{abstract}
Let $I$ be a proper ideal of a commutative noetherian ring $R$.
We study the support-free category $\Cof_I^0(R)$ consisting of the
modules $N$ for which every $\Ext_R^q(R/I,N)$ is finitely generated.
If $\grade_R(I,R)\geq2$, we construct a morphism between two objects
of $\Cof_I^0(R)$ whose kernel, image, and cokernel all lie outside
this category.  Their Ext defects are three successive shifts of
$\Ext_R^*(R/I,R)$.  This disproves the converse implication from
uniform local cohomology cofiniteness to abelianity of the
support-free category, even for nonmaximal ideals, and classifies the
perfect ideals for which $\Cof_I^0(R)$ is abelian.

We also formulate the obstruction to cofiniteness in the standard
Postnikov tower of $\RGamma_I(M)$.  For a Serre subcategory
$\mathcal S$ containing the finitely generated modules, we pass the
hyper-Ext spectral sequence to $\Mod(R)/\mathcal S$.  If only two
cohomological degrees $a<b$ can fail to be
$(\mathcal S,I)$-cofinite, the differential on page $b-a+1$ identifies the two
exceptional Ext rows in the Serre quotient.  In adjacent degrees this
is an actual map between Ext modules with kernel and cokernel in
$\mathcal S$.  We give the corresponding completion and formality
criteria and an explicit two-row example.
\end{abstract}

\maketitle

\section{Introduction}

Let $R$ be a commutative noetherian ring and let $I\subsetneq R$ be
an ideal.  Hartshorne called an $R$-module $I$-cofinite if
\[
 \Supp_R N\subseteq V(I)
 \quad\text{and}\quad
 \Ext_R^q(R/I,N)\text{ is finitely generated for every }q\geq0
\]
\cite{HartshorneCofinite}.  Omitting the support condition gives the
larger support-free category $\Cof_I^0(R)$.  Its objects are also
called $I$-ETH-cofinite modules; the terminology goes back to
Aghapournahr and Bahmanpour \cite{AghapournahrBahmanpour}, while the
category $\Cof_I^0(R)$ was isolated in its present form by
Takahashi and Wakasugi \cite{TakahashiWakasugi}.

They proved that the abelianity of
$\Cof_I^0(R)$ implies the $I$-cofiniteness of $H_I^q(M)$ for every
finitely generated $R$-module $M$, and they ask whether the converse
holds \cite[Proposition~3.8 and Question~3.10]{TakahashiWakasugi}.
Our first main result answers this question negatively: in fact, the
support-free category is not abelian whenever
$\grade_R(I,R)\geq2$.  The proof gives a single morphism whose three
defects are measured exactly by
\[
 \Ext_R^q(R/I,R),\quad
 \Ext_R^{q+1}(R/I,R),\quad
 \Ext_R^{q+2}(R/I,R).
\]
Together with the elementary projective dimension-one case, this
classifies $\Cof_I^0(R)$ for every perfect ideal.  The counterexamples
to the converse include all maximal ideals of depth at least two and,
using the small-dimensional cofiniteness theorem, nonmaximal complete
intersection ideals.

The second part concerns the derived obstruction behind cofiniteness.
For a finitely generated module $M$, the derived local cohomology
complex $\RGamma_I(M)$ is Ext-finite in the sense that every module
$H^n\RHom_R(R/I,\RGamma_I(M))$ is finitely generated, although the
individual local cohomology modules need not be cofinite.  The derived
completion criterion belongs to the theory of cohomologically cofinite
complexes developed by Porta, Shaul, and Yekutieli
\cite{PSYMGM,PSYCof}.  The standard Postnikov devissage below makes
this obstruction explicit.

Related single-exceptional degree criteria for cofinite complexes were obtained by Yang \cite{YangComplexes}, and consecutive two-row criteria appear in
\cite{KhazaeiSazeedeh}.  Our contribution on this side is the exact
spectral sequence cancellation.  After passage to the Serre quotient
$\Mod(R)/\mathcal S$, two arbitrary exceptional rows are identified
by the unique differential that can connect them.  When the rows are
adjacent, this differential is defined already on the $E_2$-page and
therefore gives an actual homomorphism between the original Ext
modules, with kernel and cokernel in $\mathcal S$.

\section{Serre-class cofiniteness}\label{sec:setup}

Write $\Mod(R)$ for the category of all $R$-modules,
$\operatorname{mod}(R)$ for the finitely generated ones, and
$\D(R)$ for the cohomologically indexed derived category.  We write $\D^{\mathrm b}(R)$ for the full
subcategory of objects with bounded cohomology, 
$\D_{\mathrm f}^{\mathrm b}(R)$ for the full subcategory of objects
with bounded finitely generated cohomology, and $\LComp_I$ for derived
$I$-adic completion.  For a module $M$, set
\[
 \cd(I,M)=\sup\{q\mid H_I^q(M)\neq0\}.
\]

Let $\mathcal S\subseteq\Mod(R)$ be a Serre subcategory containing
$\operatorname{mod}(R)$.  An $R$-module $N$ is
\emph{$(\mathcal S,I)$-cofinite} if
\[
 \Supp_R N\subseteq V(I)
 \quad\text{and}\quad
 \Ext_R^q(R/I,N)\in\mathcal S
 \quad(q\geq0).
\]
For $\mathcal S=\operatorname{mod}(R)$ this is ordinary
$I$-cofiniteness; we denote the corresponding full category by
$\Cof_I(R)$.  Let
\[
 Q:\Mod(R)\longrightarrow\Mod(R)/\mathcal S
\]
be the exact Serre quotient functor; thus, a homomorphism becomes an
isomorphism under $Q$ exactly when its kernel and cokernel belong to
$\mathcal S$.

An object $X\in\D(R)$ is \emph{derived $I$-torsion} if
$X\simeq\RGamma_I(X)$.  Define
\[
 \mathsf E_{I,\mathcal S}(R)=
 \left\{
 X\in\D^{\mathrm b}(R)\ \middle|\
 \begin{array}{l}
 X\simeq\RGamma_I(X),\\
 H^n\RHom_R(R/I,X)\in\mathcal S\text{ for every }n
 \end{array}
 \right\}.
\]
Over a noetherian ring, an object is derived $I$-torsion precisely when all its cohomology modules
are $I$-torsion \cite[Corollary~4.32]{PSYMGM}. Hence the derived $I$-torsion objects form a thick subcategory of $\D(R)$. The second condition in the definition of $\mathsf E_{I,\mathcal S}(R)$ is also stable under shifts, cones, 
and direct summands, because $\mathcal S$ is a Serre subcategory. Thus $\mathsf E_{I,\mathcal S}(R)$ is thick.   Consequently, for every $I$-torsion
module $N$,
\[
 N\text{ is }(\mathcal S,I)\text{-cofinite}
 \quad\Longleftrightarrow\quad
 N[0]\in\mathsf E_{I,\mathcal S}(R).
\]

\section{The grade obstruction}\label{sec:grade}

For the support-free category, set
\[
 \Cof_I^0(R)=
 \{N\in\Mod(R)\mid
   \Ext_R^q(R/I,N)\text{ is finitely generated for all }q\geq0\}.
\]

\begin{lemma}
\label{lem:pd-one}
If $\pd_R(R/I)\leq1$, then $\Cof_I^0(R)$ is an abelian
subcategory of $\Mod(R)$.
\end{lemma}

\begin{proof}
Let $A=R/I$, let $f:X\to Y$ be a morphism in $\Cof_I^0(R)$,
and put $K=\ker f$, $B=\operatorname{im}f$, $C=\operatorname{coker}f$.
Since $B\subseteq Y$, the module $\Hom_R(A,B)$ is a submodule of
the finitely generated module $\Hom_R(A,Y)$; it is therefore
finitely generated.  The exact sequence $0\to K\to X\to B\to0$ gives
\[
 \Ext_R^1(A,X)\longrightarrow\Ext_R^1(A,B)
 \longrightarrow\Ext_R^2(A,K)=0.
\]
Thus $\Ext_R^1(A,B)$ is a quotient of the finitely generated module
$\Ext_R^1(A,X)$.  Since $\pd_R A\leq1$, all higher Ext modules
vanish, and hence $B\in\Cof_I^0(R)$.

The same short exact sequence yields the exact segment
\begin{align*}
 0&\longrightarrow\Hom_R(A,K)\longrightarrow\Hom_R(A,X)
   \longrightarrow\Hom_R(A,B)\\
  &\longrightarrow\Ext_R^1(A,K)\longrightarrow\Ext_R^1(A,X)
   \longrightarrow\Ext_R^1(A,B)\longrightarrow0.
\end{align*}
All modules in this sequence except possibly $\Hom_R(A,K)$ and
$\Ext_R^1(A,K)$ are finitely generated.  Exactness and the noetherian
hypothesis show that these two modules are finitely generated as well;
therefore $K\in\Cof_I^0(R)$.  Applying the same argument to
$0\to B\to Y\to C\to0$, or directly using its long exact Ext sequence,
gives $C\in\Cof_I^0(R)$.

The full subcategory $\Cof_I^0(R)$ contains the zero module and is
closed under finite direct sums.  Since the kernel and cokernel of
every morphism between its objects, computed in $\Mod(R)$, again
belong to it, $\Cof_I^0(R)$ is an abelian subcategory of $\Mod(R)$.
\end{proof}

\begin{theorem}\label{thm:grade}
Let $R$ be a commutative noetherian ring, let $I\subsetneq R$, and
suppose that
\[
 g=\grade_R(I,R)
   =\inf\{q\geq0\mid\Ext_R^q(R/I,R)\neq0\}\geq2.
\]
For every infinite set $\Lambda$ there is an $R$-linear map
$f:P\to J$ such that $P,J\in\Cof_I^0(R)$, while none of
 $\ker f,\ \operatorname{im}f,\ \operatorname{coker}f$
belongs to $\Cof_I^0(R)$.  More precisely, for every $q\geq0$,
\begin{align*}
 \Ext_R^q(R/I,\ker f)
   &\cong \Ext_R^q(R/I,R)^{(\Lambda)},\\
 \Ext_R^q(R/I,\operatorname{im}f)
   &\cong \Ext_R^{q+1}(R/I,R)^{(\Lambda)},\\
 \Ext_R^q(R/I,\operatorname{coker}f)
   &\cong \Ext_R^{q+2}(R/I,R)^{(\Lambda)}.
\end{align*}
In particular, the three defects are not finitely generated in
degrees $g$, $g-1$, and $g-2$, respectively, and
$\Cof_I^0(R)$ is not abelian.
\end{theorem}

\begin{proof}
Since $R$ is noetherian and $g\geq2$, the grade hypothesis provides
an $R$-regular element $x\in I$.  Put $L=R_x/R$.  Since $x\in I$,
one has $(R/I)_x\cong R_x/IR_x=0$: indeed, $x$ is invertible in
$R_x$, and hence $1=x^{-1}x\in IR_x$, so $IR_x=R_x$.

The finitely generated module $R/I$ admits a resolution by finitely
generated free $R$-modules in every degree.  Localizing this resolution
at $x$ and using the natural identification of the corresponding Hom
complexes gives
\[
 \Ext_R^q(R/I,R_x)
 \cong\Ext_{R_x}^q((R/I)_x,R_x)=0
 \qquad(q\geq0).
\]
The long exact Ext sequence associated with
\[
 0\longrightarrow R\longrightarrow R_x\longrightarrow L
 \longrightarrow0
\]
therefore yields
\[
 \Ext_R^q(R/I,L)\cong\Ext_R^{q+1}(R/I,R)
 \qquad(q\geq0).
\]
In particular,
\[
 \Hom_R(R/I,L)\cong\Ext_R^1(R/I,R)=0,
\]
where the final equality follows from $g\geq2$.

Set
$
 K=R^{(\Lambda)},\ 
 P=R_x^{(\Lambda)},\ 
 B=L^{(\Lambda)}.$
The same degreewise finite free resolution shows that
$\Ext_R^q(R/I,-)$ commutes with arbitrary direct sums.  Hence
\[
 \Ext_R^q(R/I,P)=0,\quad
 \Ext_R^q(R/I,K)\cong\Ext_R^q(R/I,R)^{(\Lambda)}
\]
and
\[
 \Ext_R^q(R/I,B)\cong
 \Ext_R^{q+1}(R/I,R)^{(\Lambda)}.
\]
In particular, $\Hom_R(R/I,B)=0$.

Let $B\hookrightarrow J$ be an injective envelope.  We claim that
$\Hom_R(R/I,J)=0$.  Otherwise, the nonzero image $U$ of a map
$R/I\to J$ would satisfy $IU=0$.  Since $B\subseteq J$ is essential,
$U\cap B\neq0$.  Any nonzero element of $U\cap B$ is annihilated by
$I$ and therefore determines a nonzero map $R/I\to B$, a
contradiction.  Since $J$ is injective,
\[
 \Ext_R^q(R/I,J)=0\quad(q\geq0).
\]

The coproduct of the localization sequence gives
$0\to K\to P\twoheadrightarrow B\to0$.  Define $f$ as the composite
\[
 P\twoheadrightarrow B\hookrightarrow J.
\]
Then $\ker f=K$, $\operatorname{im}f=B$, and, if $C=J/B$,
$\operatorname{coker}f=C$.  The long exact Ext sequence of
$0\to B\to J\to C\to0$ gives
\[
 \Ext_R^q(R/I,C)
 \cong\Ext_R^{q+1}(R/I,B)
 \cong\Ext_R^{q+2}(R/I,R)^{(\Lambda)}.
\]
This proves the three formulas.  The module
$\Ext_R^g(R/I,R)$ is nonzero and finitely generated.  Its direct sum
over an infinite set is not finitely generated, which proves all
three failures.  Finally, $P,J\in\Cof_I^0(R)$ because every relevant
Ext module vanishes.
\end{proof}

\begin{corollary}\label{cor:perfect}
Suppose that $I$ is perfect, that is,
$\pd_R(R/I)=\grade_R(I,R)<\infty$.  Then
\[
 \Cof_I^0(R)\text{ is abelian}
 \quad\Longleftrightarrow\quad
 \pd_R(R/I)\leq1.
\]
If $g=\pd_R(R/I)\geq2$, the three defects in
\Cref{thm:grade} each have exactly one nonzero Ext group, in degrees
$g,g-1,g-2$, and all three are shifts of
$\Ext_R^g(R/I,R)^{(\Lambda)}$.
If $I$ is generated by an $R$-regular sequence of length $g$, this
module is $(R/I)^{(\Lambda)}$.

In particular, if $(R,\mathfrak m,k)$ is regular local of dimension
$d$, then $\Cof_{\mathfrak m}^0(R)$ is abelian exactly when $d\leq1$.
\end{corollary}

\begin{proof}
If $\pd_R(R/I)\leq1$, apply Lemma~\ref{lem:pd-one}.  If the common
projective dimension and grade is at least two, apply
\Cref{thm:grade}.  For a perfect ideal, the module
$\Ext_R^q(R/I,R)$ vanishes outside the common degree $g$.  For a
regular sequence, the Koszul resolution identifies its degree-$g$
Ext module with $R/I$.  The final assertion follows from
$\pd_R k=\depth R=\dim R$ in a regular local ring.
\end{proof}

\begin{corollary}
\label{cor:negative}
Assume that $\grade_R(I,R)\geq2$ and that
\[
 H_I^q(M)\text{ is }I\text{-cofinite}
 \quad\text{for every finitely generated }M\text{ and every }q.
\]
Then the converse to
\cite[Proposition~3.8]{TakahashiWakasugi} fails for $(R,I)$:
$\Cof_I^0(R)$ is not abelian.  Moreover,
\[
 \Cof_I(R)\subsetneq\Cof_I^0(R),
\]
and the supported category $\Cof_I(R)$ is abelian.

The hypotheses hold in each of the following cases:
\begin{enumerate}[label=\textup{(\alph*)}]
\item $(R,\mathfrak m)$ is local, $I=\mathfrak m$, and
      $\depth R\geq2$;
\item $R=k[[x,y,z]]$ and $I=(x,y)$.
\end{enumerate}
\end{corollary}

\begin{proof}
Nonabelianity is \Cref{thm:grade}.  Choose the regular element
$x\in I$ used there.  Then $R_x\in\Cof_I^0(R)$ because all
$\Ext_R^q(R/I,R_x)$ vanish, whereas
$\Supp_R(R_x)\nsubseteq V(I)$.  Thus the displayed inclusion is
strict.  Under the uniform cofiniteness hypothesis, Bahmanpour's
criterion \cite[Theorem~3]{BahmanpourHartshorne} implies that
$\dim H_I^q(R)\leq1$ for every $q\geq2$; the resulting abelianity
criterion then shows that $\Cof_I(R)$ is abelian
\cite{BahmanpourSecond}.

For (a), every $H_{\mathfrak m}^q(M)$ is Artinian
\cite[Theorem~7.1.3]{BrodmannSharp}.  A resolution of $k$ by
degreewise finite free modules shows that
$\Ext_R^p(k,H_{\mathfrak m}^q(M))$ is Artinian.  It is annihilated by
$\mathfrak m$, hence is a finite-dimensional $k$-vector space.  Thus
every $H_{\mathfrak m}^q(M)$ is $\mathfrak m$-cofinite.

For (b), the sequence $x,y$ is regular, so the grade is two, while
$\dim R/I=1$.  The cofiniteness theorem for ideals of quotient
dimension at most one gives the uniform hypothesis
\cite[Theorem~2.6]{BahmanpourNaghipourSmall}.
\end{proof}

\section{Postnikov devissage and completion}\label{sec:postnikov}

Throughout this section, let $M$ be a finitely generated $R$-module and set
\[
 T_M=\RGamma_I(M).
\]

\begin{proposition}[Postnikov criterion]\label{prop:postnikov}
The object $T_M$ belongs to $\mathsf E_{I,\mathcal S}(R)$.  The
following conditions are equivalent:
\begin{enumerate}[label=\textup{(\roman*)}]
\item\label{post-all}
      every $H_I^q(M)$ is $(\mathcal S,I)$-cofinite;
\item\label{post-trunc}
      $\tau_{\leq q}T_M\in\mathsf E_{I,\mathcal S}(R)$ for every $q$;
\item\label{post-finite}
      if $T_M\neq0$ and $c=\cd(I,M)$, then
      $\tau_{\leq q}T_M\in\mathsf E_{I,\mathcal S}(R)$ for
      $0\leq q<c$.
\end{enumerate}

If $\mathcal S=\operatorname{mod}(R)$ and $R$ is $I$-adically
complete, these conditions are also equivalent to each of the
following:
\begin{enumerate}[label=\textup{(\roman*)},resume]
\item
      $\LComp_I(\tau_{\leq q}T_M)\in
       \D_{\mathrm f}^{\mathrm b}(R)$ for every $q$;
\item
      $\LComp_I(H_I^q(M))\in
       \D_{\mathrm f}^{\mathrm b}(R)$ for every $q$.
\end{enumerate}
Under the same completeness assumption, $\LComp_I(T_M)\simeq M$.
\end{proposition}

\begin{proof}
A finite set of generators of $I$ gives a bounded \v{C}ech model for
$T_M$, so $T_M\in\D^{\mathrm b}(R)$.  Derived torsion is idempotent
\cite[Theorem~1.1]{PSYMGM}; hence $\RGamma_I(T_M)\simeq T_M$.
Since $R/I$ is derived $I$-torsion, the standard derived-torsion
adjunction gives
\[
 \RHom_R(R/I,T_M)\simeq\RHom_R(R/I,M).
\]
The cohomology modules on the right are the modules
$\Ext_R^n(R/I,M)$, and they are finitely generated because both
$R/I$ and $M$ are finitely generated over the noetherian ring $R$.
They therefore belong to $\mathcal S$, proving
$T_M\in\mathsf E_{I,\mathcal S}(R)$.

Each $H_I^q(M)$ is $I$-torsion.  For every $q$ there is a standard
triangle
\[
 \tau_{\leq q-1}T_M\longrightarrow\tau_{\leq q}T_M
 \longrightarrow H_I^q(M)[-q]\longrightarrow .
\]
Because $\mathsf E_{I,\mathcal S}(R)$ is thick, these triangles give,
by finite induction along the Postnikov tower, the equivalence of
\ref{post-all} and \ref{post-trunc}.  If $T_M\neq0$ and $c=\cd(I,M)$,
then $\tau_{\leq c}T_M=T_M$ already belongs to
$\mathsf E_{I,\mathcal S}(R)$, while $\tau_{\leq q}T_M=0$ for $q<0$.
Thus the same triangles reduce the test to the finite list in
\ref{post-finite}; this also covers $c=0$, when that list is empty.
If $T_M=0$, all local cohomology modules vanish and the assertions
are immediate.

Now suppose that $\mathcal S=\operatorname{mod}(R)$ and that $R$ is
$I$-adically complete.  For a bounded derived $I$-torsion complex,
Porta--Shaul--Yekutieli identify the condition that all
$H^n\RHom_R(R/I,-)$ are finitely generated with cohomological
$I$-cofiniteness, and identify the latter with the requirement that
its derived completion belong to $\D_{\mathrm f}^{\mathrm b}(R)$
\cite[Proposition~3.3 and Theorem~3.10]{PSYCof}.  Here the Ext
modules are annihilated by $I$, so finite generation over $R/I$ and
over $R$ are equivalent.  Applying this criterion to the truncations
and to the individual modules $H_I^q(M)[0]$ proves the equivalence
with the final two conditions.  Finally, Matlis--Greenlees--May
equivalence and the ordinary $I$-adic completeness of the finitely
generated module $M$ give \cite[Theorem~1.1]{PSYMGM}
\[
 \LComp_I(T_M)
 \simeq\LComp_I(\RGamma_I(M))
 \simeq\LComp_I(M)
 \simeq M.
\]
\end{proof}

\begin{corollary}[Formality]\label{cor:formality}
If $\RGamma_I(M)\simeq\bigoplus_q H_I^q(M)[-q]$ in $\D(R)$,
then every $H_I^q(M)$ is $(\mathcal S,I)$-cofinite.  In particular,
if $H_I^q(M)=0$ for $q\neq c$, then
\[
 \Ext_R^p(R/I,H_I^c(M))
 \cong\Ext_R^{p+c}(R/I,M)
 \quad(p\geq0).
\]
\end{corollary}

\begin{proof}
Since $T_M\in\D^{\mathrm b}(R)$, only finitely many summands in the
displayed decomposition are nonzero.  Apply $\RHom_R(R/I,-)$ and use
\[
 \RHom_R(R/I,\RGamma_I(M))\simeq\RHom_R(R/I,M).
\]
For each $n$, this expresses the finitely generated module
$\Ext_R^n(R/I,M)$ as a finite direct sum of modules
$\Ext_R^{n-q}(R/I,H_I^q(M))$.  Every summand belongs to
$\mathcal S$, and the support condition is automatic.  The
single-row case gives the displayed isomorphism.
\end{proof}

\section{The Serre-quotient differential}\label{sec:quotient}

\begin{theorem}\label{thm:two-rows}
Let $X\in\mathsf E_{I,\mathcal S}(R)$, and let $a<b$ be integers.
Assume that $H^q(X)$ is $(\mathcal S,I)$-cofinite for every
$q\notin\{a,b\}$.  Set $r=b-a+1$.  Consider the strongly convergent
hyper-Ext spectral sequence
\[
 E_2^{p,q}=\Ext_R^p(R/I,H^q(X))
 \quad\Longrightarrow\quad
 H^{p+q}\RHom_R(R/I,X),
\]
with $d_t^{p,q}:E_t^{p,q}\to E_t^{p+t,q-t+1}$.  Then:
\begin{enumerate}[label=\textup{(\roman*)}]
\item the actual page-$r$ differential
      \[
       d_r^{p,b}:E_r^{p,b}\longrightarrow E_r^{p+r,a}
      \]
      has kernel and cokernel in $\mathcal S$ for every $p\geq0$;
\item the page-transition identifications and $Q(d_r^{p,b})$ induce
      isomorphisms
      \[
       Q\Ext_R^p(R/I,H^b(X))
       \simeq
       Q\Ext_R^{p+r}(R/I,H^a(X))
       \qquad(p\geq0);
      \]
\item
      \[
       \Ext_R^j(R/I,H^a(X))\in\mathcal S
       \qquad(0\leq j<r);
      \]
\item $H^a(X)$ is $(\mathcal S,I)$-cofinite if and only if
      $H^b(X)$ is $(\mathcal S,I)$-cofinite.
\end{enumerate}
For $r>2$, the isomorphisms in \textup{(ii)} need not be induced by
homomorphisms between the displayed Ext modules: the differential
$d_r$ is defined on the $E_r$-page.
\end{theorem}

\begin{proof}
Because $X$ has bounded cohomology, the spectral sequence is bounded
in the vertical direction and is strongly convergent.  In particular,
each abutment module has a finite filtration whose successive
subquotients are the corresponding $E_\infty^{p,q}$.  Since
$X\in\mathsf E_{I,\mathcal S}(R)$, every abutment module belongs to
$\mathcal S$; as $\mathcal S$ is a Serre subcategory, every
$E_\infty^{p,q}$ belongs to $\mathcal S$ as well.

Apply the exact functor $Q$ pagewise.  Exactness ensures that taking
page homology commutes with $Q$, so
\[
 \overline E_t^{p,q}=Q(E_t^{p,q})
\]
is a spectral sequence with zero $E_\infty$-page.  By hypothesis,
$\overline E_2^{p,q}=0$ unless $q=a$ or $q=b$.  For
$2\leq t<r$, every differential with one endpoint in either
remaining row has its other endpoint in a zero row.  Hence the
canonical page-transition maps identify
\[
 \overline E_2^{p,b}\simeq\overline E_r^{p,b},
 \quad
 \overline E_2^{j,a}\simeq\overline E_r^{j,a}.
\]

On page $r$, the only possible differential between the two nonzero
rows is
\[
 \overline d_r^{p,b}:
 \overline E_r^{p,b}\longrightarrow
 \overline E_r^{p+r,a}.
\]
There is no incoming differential to the upper row and no outgoing
differential from the lower row.  Consequently,
\[
 \overline E_{r+1}^{p,b}=\ker\overline d_r^{p,b},
 \quad
 \overline E_{r+1}^{p+r,a}=\operatorname{coker}\overline d_r^{p,b}.
\]
For $t>r$ no differential can connect the two remaining rows, so these
terms are already stable.  The $E_\infty$-page is zero; hence the
kernel and cokernel above vanish and $\overline d_r^{p,b}$ is an
isomorphism.  Since $Q$ is exact, it preserves kernels and cokernels.
Thus the original differential $d_r^{p,b}$ has kernel and cokernel in
$\mathcal S$, proving (i), and the page-transition identifications
give (ii).

For $0\leq j<r$, the term $\overline E_r^{j,a}$ has no incoming
page-$r$ differential, because its possible source has first index
$j-r<0$, and it has no outgoing differential.  All later differentials
also have a zero endpoint, so this term is stable and must vanish.
This proves (iii).  Finally, the support conditions in (iv) are
automatic because $X$ is derived $I$-torsion.  Part (iii) controls the
Ext modules of $H^a(X)$ in degrees below $r$, while (ii) identifies,
in the Serre quotient, all remaining Ext modules of $H^a(X)$ with the
Ext modules of $H^b(X)$.  Therefore one exceptional cohomology module
is $(\mathcal S,I)$-cofinite if and only if the other is.
\end{proof}

\begin{corollary}\label{cor:adjacent}
Let $M$ be finitely generated with $\cd(I,M)\leq2$, and write
$H^q=H_I^q(M)$.  For every $p\geq0$, the $E_2$ differential
\[
 \delta_p=d_2^{p,2}:
 \Ext_R^p(R/I,H^2)\longrightarrow
 \Ext_R^{p+2}(R/I,H^1)
\]
has kernel and cokernel in $\mathcal S$.  Moreover,
\[
 \Hom_R(R/I,H^1),\quad\Ext_R^1(R/I,H^1)\in\mathcal S.
\]
Consequently, the following are equivalent:
\[
 \text{all }H_I^q(M)\text{ are }(\mathcal S,I)\text{-cofinite},
\quad
 H_I^1(M)\text{ is }(\mathcal S,I)\text{-cofinite},
\quad
 H_I^2(M)\text{ is }(\mathcal S,I)\text{-cofinite}.
\]
\end{corollary}

\begin{proof}
Apply \Cref{thm:two-rows} to $X=T_M$, $a=1$, and $b=2$.
The row $q=0$ is cofinite because
$H_I^0(M)=\Gamma_I(M)$ is a finitely generated $I$-torsion
submodule of $M$, and all rows above $2$ vanish.  Here $r=2$, so
$E_r=E_2$ and the differential is an actual homomorphism between the
displayed Ext modules.
\end{proof}

\begin{remark}
Related single exceptional-degree criteria, without an explicit
description of the differential, are proved by Yang
\cite{YangComplexes}.  Consecutive two-row criteria in the ordinary
cofinite setting also appear in
\cite[Proposition~2.13]{KhazaeiSazeedeh}.  The content of
Theorem~\ref{thm:two-rows} and corollary~\ref{cor:adjacent} is the
explicit cancellation in the Serre quotient, including the
higher-page relation for nonadjacent rows.
\end{remark}

The following example realizes the adjacent two-row cancellation
explicitly: a known non-finiteness defect in the upper local
cohomology row is transported by $d_2$ to the lower row.

\begin{example}\label{ex:paired}
Take $\mathcal S=\operatorname{mod}(R)$ and let
$R=k[[x,y,z]]$, $I=(xy,xz)=(x)\cap(y,z)$.
Bahmanpour and Naghipour prove that
$\Hom_R(R/I,H_I^2(R))$ is not finitely generated
\cite[Theorem~3.8]{BahmanpourNaghipourMatlis}.  Since $I$ has two
generators, $\cd(I,R)\leq2$, and Corollary~\ref{cor:adjacent} implies that
$H_I^1(R)$ is not $I$-cofinite.

The Mayer--Vietoris sequence for $(x)$ and $(y,z)$, together with
\[
 H_{(x,y,z)}^1(R)=H_{(x,y,z)}^2(R)=0,
 \quad H_{(y,z)}^1(R)=0,
\]
gives
\[
 H_I^1(R)\cong H_{(x)}^1(R)=R_x/R.
\]
The map $\delta_0$ has finitely generated kernel and cokernel.
Its source is not finitely generated.  If its target were finitely
generated, then its submodule $\operatorname{im}\delta_0$ would be
finitely generated; together with the finite generation of
$\ker\delta_0$, this would force the source to be finitely generated,
a contradiction.  Hence $\Ext_R^2(R/I,R_x/R)$ is not finitely
generated.  Thus the differential $\delta_0$ transfers the known
defect of $H_I^2(R)$ to the explicitly identified module
$H_I^1(R)\cong R_x/R$.
\end{example}






\end{document}